\documentclass[hidelinks,onefignum,onetabnum]{siamart251216}

\usepackage{amsfonts}
\usepackage{amsmath}
\usepackage{accents}
\usepackage{enumerate}
\usepackage{graphicx}
\usepackage{epstopdf}
\usepackage{algorithmic}
\usepackage{xcolor}
\usepackage{booktabs}

\ifpdf
  \DeclareGraphicsExtensions{.eps,.pdf,.png,.jpg}
\else
  \DeclareGraphicsExtensions{.eps}
\fi

\newsiamremark{remark}{Remark}
\newsiamremark{hypothesis}{Hypothesis}
\crefname{hypothesis}{Hypothesis}{Hypotheses}
\newsiamthm{claim}{Claim}

\headers{Morton-Freudenthal-Kuhn Curves for Hybrid AMR}{L. Dreyer, J. Albrecht Holke, S. Beuchler, and C. Hergl}

\title{A Morton-Freudenthal-Kuhn Space-Filling Curve for Hybrid Adaptive Mesh Refinement\thanks{
\funding{The authors Dreyer, Beuchler, and Hergl have been supported by the Deutsche Forschungsgemeinschaft (DFG) under Germany’s Excellence Strategy within the Cluster of Excellence PhoenixD (EXC 2122, Project ID 390833453).
The authors Dreyer and Albrecht Holke acknowledge funding by the DFG under grant no. 467255783 (“Hybride AMR-Simulationen”).}}}
\newcommand{\DLR}{Institute of Software Technology, DLR, Linder Höhe, 51147 Cologne, Germany }

\author{Lukas Dreyer\thanks{Institute of Applied Mathematics (IfAM) and Cluster of
Excellence PhoenixD (Photonics, Optics, and Engineering - Innovation Across Disciplines), Leibniz
University Hannover, Welfengarten 1, 30167 Hannover, Germany (\email{dreyer@ifam.uni-hannover.de}).}\and
  Johannes Albrecht Holke\thanks{\DLR} \and
  Sven Beuchler \footnotemark[2] \and
  Chiara Hergl \footnotemark[2]
  }

\ifpdf
\hypersetup{
  pdftitle={Morton-Freudenthal-Kuhn Curves for Hybrid AMR},
  pdfauthor={L. Dreyer}
}
\fi

\usepackage{amsopn}

\usepackage{xcolor,colortbl}
\usepackage{ulem}
\definecolor{turquoise}{rgb}{0.19, 0.84, 0.78}

\newcommand{\firstvar}{\mathsf{x} }
\newcommand{\secondvar}{\mathsf{y} }
\newcommand{\forcedvar}{\mathsf{f} }
\newcommand{\equalvar}{\mathsf{e} }
\newcommand{\sumvar}{\mathsf{s} }
\newcommand{\carryvar}{\mathsf{c} }
\newcommand{\typevar}{\mathsf{t} }
\newcommand{\bxor}{\text{\textasciicircum }}
\newcommand{\band}{\& }
\newcommand{\bnot}{\sim}
\newcommand{\bor}{| }
\newcommand{\linearid}{\operatorname{linearid}}
\newcommand{\numdesc}[1]{\operatorname{n_d}(#1)}

\newcommand{\itemref}[1]{\hyperref[#1]{\ref*{#1}}}

\newcommand{\siblingsum}[1]{%
\sum_{\substack{
s\in \operatorname{siblings}(#1)\\
s<#1
}}%
\numdesc{s}
}
\newcommand{\siblingsumequal}[1]{
\sum_{\substack{
s\in \operatorname{siblings}(#1)\\
s\leq #1
}}%
\numdesc{s}
}

\newcommand{\numdescsum}[2]{%
\sum_{a\in \operatorname{ancs}[#1,#2)}%
\siblingsum{a}
}

\usepackage{subcaption}
\usepackage{diagbox}
\usepackage{bbm}

\begin{document}

\maketitle

\begin{abstract}
Space-filling curves (SFCs) are a powerful tool for scalable adaptive mesh refinement, but existing SFC implementations are often specialized to individual element types. 
In this paper, we introduce a new SFC for a general class of elements that combines the Morton SFC for hexahedral elements with the Freudenthal–Kuhn triangulation for simplices.
By considering subsets of the inequalities $x_i\leq x_j$, we construct SFCs for all common element shapes in up to three dimensions.
The resulting construction can be implemented efficiently in a templated framework using bit operations and a small set of pre-generated lookup tables, allowing a common implementation for different element types.
We demonstrate this approach through an implementation in the open-source library t8code and benchmark it on the CARO supercomputer.
The new SFC shows performance increases of up to $40\%$, with a smaller memory footprint per element and a quarter of the lines of code compared to existing implementations.
\end{abstract}



\section{Introduction}
The efficient management and processing of large meshes is a central challenge in high-performance numerical simulations. Adaptive mesh refinement (AMR) provides an effective approach to reducing the associated computational cost by locally increasing the mesh resolution where required \cite{berger1984adaptive}. In the finite element method, adaptive meshes allow computational resources to be distributed efficiently by increasing the resolution in regions where the solution exhibits complex or rapidly varying behavior, see e.g. \cite{bangerth2003adaptive} and the references therein. For large-scale parallel simulations, however, efficient partitioning and distribution of the resulting hierarchical meshes is essential.

Space-filling curves (SFCs) provide an ordering of the elements of a hierarchical mesh that can be exploited for partitioning and distributing the mesh across parallel computing systems. By preserving a degree of spatial locality, SFCs allow geometric proximity to be reflected in the resulting one-dimensional ordering and can therefore be used to obtain efficient mesh partitions while limiting communication between partitions.
These techniques are also employed in established software libraries for SFC-based AMR, such as \texttt{p4est} \cite{burstedde_p4est_2011}, which is specialized to quadrilateral and hexahedral meshes and uses Morton-type orderings, and the more general-purpose \texttt{t8code} \cite{holke_t8code_2023}, which supports a broader range of element types and refinement schemes.

The Morton SFC \cite{morton1966computer} is one of the most widely used constructions for quadrilateral and hexahedral elements. Other SFCs, including the Sierpiński \cite{sierpinski1915courbe}, Peano \cite{peano_sur_1890}, and Hilbert \cite{hilbert1935stetige} curves, as well as their extensions to higher dimensions, have also been investigated \cite{bader_space-filling_2013,haverkort_sixteen_2018}.
For simplicial meshes, Holke \cite{burstedde_tetrahedral_2016} introduced SFCs for triangles and tetrahedra, while Knapp extended these concepts to prisms \cite{knapp_adaptive_2017} and pyramids \cite{knapp_space-filling_nodate}. 
These approaches are generally tailored to specific element types and their corresponding refinement strategies.
A unified construction that supports different element types within a common framework is therefore desirable, in particular for hybrid meshes.

Hybrid meshes combine different types of elements and can provide greater flexibility in the discretization of complex geometries. Early approaches, such as those of Benek et al. \cite{benek1983flexible}, combined different meshes by coupling overlapping regions, while Zhang and Groth \cite{zhang2011parallel} considered block-based approaches for adaptive simulations on hybrid multi-block meshes. More recent work has demonstrated the use of AMR on hybrid unstructured meshes. For example, Papoutsakis et al. \cite{papoutsakis2018efficient} introduced an adaptive implementation of the discontinuous Galerkin method based on a topological representation of the computational mesh. More recently, Mann and Rude \cite{mann2025k} combined hybrid AMR techniques with tree-based approaches. Such hybrid meshes pose an additional challenge for SFC-based AMR, since different element types generally require different refinement rules and consequently different SFC constructions.

The refinement strategy forms the basis for constructing an SFC on a hierarchical mesh, as it determines the relationship between parent and child elements and thereby their ordering along the curve. While a hypercube has a canonical refinement into $2^d$ congruent subelements, a direct analogue is not available for simplices \cite{freudenthal_simplizialzerlegungen_1942}. Freudenthal \cite{freudenthal_simplizialzerlegungen_1942} introduced a construction in which a simplex is represented by a chain of inequalities. The resulting subdivision of a hypercube into simplices provides a natural connection between the ordering of coordinates and the refinement of simplicial elements. Since the resulting simplices belong to a bounded number of similarity classes, their geometric properties remain uniformly bounded. The corresponding construction can be generalized by subdividing each edge into more than two segments \cite{goncalves_algorithm_2006,edelsbrunner_edgewise_2000}.

In this work, we introduce a new class of SFCs, termed Morton--Freudenthal--Kuhn (MFK) curves, for hierarchical meshes containing different element types. The construction generalizes the Morton ordering for hypercubic elements, as well as the Freudenthal--Kuhn construction for simplices within a common framework. The underlying refinement rules are represented by sets of inequalities, which can in turn be interpreted as directed graphs. This representation provides a uniform way of deriving the ordering of hierarchical elements for different element types and refinement strategies. In particular, it allows the resulting SFCs to be implemented using a common templated framework based on bit operations and a small number of pre-generated lookup tables.

The proposed construction enables the same implementation strategy to be applied to different element types and therefore facilitates the integration of SFC-based AMR into software frameworks supporting hybrid meshes. We demonstrate this approach through an implementation in the open-source AMR library \texttt{t8code} \cite{holke_t8code_2023}. The efficiency of the resulting SFC is evaluated on the CARO\cite{CARO} supercomputer. The benchmarks demonstrate runtime improvements of up to $40\%$ compared to the previous SFC implementations, while also reducing the memory footprint per element and requiring approximately one quarter as many lines of code. These results demonstrate the potential of the MFK construction as a unified and efficient approach to SFC-based adaptive mesh refinement on hybrid meshes.

The paper is organized as follows.
We first review the basics of tree-based AMR using space-filling curves.
In \autoref{sec:new_sfc}, we introduce a new space-filling curve based on cutting planes.
We show that parents and ancestors can be efficiently computed.
Finally, we compare the new implementation against the current one and investigate the scalability of creating, adapting, partitioning and searching the mesh in \autoref{sec:results}.
The publication finishes with a conclusion and outlook in \autoref{sec:outlook}.
In \autoref{sec:linearid}, a fact about SFC-indices well-known in the community that is not yet proven in the literature is given for completeness.

\section{Fundamentals}
In this section the basic notions of tree-structured refinement and discrete space-filling curves \cite{holke_scalable_2018} are described. 
We introduce the high- and low-level interface for tree-based AMR used in \texttt{t8code}.
Some well known properties of type-based recursive refinement, with focus on refinements embedded into the hypercube refinement, are presented.
Finally, we review the main idea behind the Freudenthal–Kuhn triangulation for simplices and introduce the graph-theoretic concepts required to extend the approach to different element shapes.

\subsection{Tree-structured refinement}
In tree-structured refinement, each \emph{element} of an unstructured conforming coarse mesh is repeatedly refined locally.
Each element can be refined into \emph{children}, ordered by their \emph{childid}. In this process, the original element is called \emph{parent}.
For each coarse mesh element, the repeated local refinement is collected in a tree-structure, by adding edges from the parent to all of their children.
Multiple trees are combined into a \emph{forest}, that allows to represent more complex geometries.

The tree structure is formalized by \emph{refinement spaces} \cite{holke_scalable_2018}.
We use finite refinement spaces, whereby the formalism presented in \cite{holke_scalable_2018} offers the possibility of also considering infinite refinement spaces, but only when there is an infinite chain of single children. 
Restricting the maximum refinement level allows the use of fixed size integers to represent refined elements.

\begin{definition}[Holke \cite{holke_scalable_2018} Def. 3.3 and Prop. 3.4]
A \emph{finite refinement space} of maximum level $L$ is a tuple $(S,R,\ell)$, 
where $S$ is the set of possible elements. 
The mapping $\ell: S \rightarrow \{0, \dots, L\}$ is referred to as the \emph{levelmap}. Therefore, $S$ can be divided into the elements at a certain level:
$S=\bigcup_l S_l$, with $S_l = \ell^{-1}(l)$.
The \emph{refinement map}
$R = \bigcup_l R_l$, with $R_l : S_l \rightarrow \mathcal{P}(S_{l+1}) = \{X|X\subseteq S_{l+1}\}$
must fulfill
$R_l(x) \cap R_l(y) = \emptyset $, for $x,y \in S, x\neq y$
and
$ \bigcup_{x\in S_l} R_l(x) = S_{l+1}$.

The set of \emph{refinements} $\mathfrak{R}$ is defined recursively:
$\{s\}\in \mathfrak{R} $ for $s\in S_0$.
If a refinement $r\in \mathfrak{R}$ and $E \in R$, then also $r / E\,\cup\,R^{l(E)}(E) \in \mathfrak{R}$.
The elements of a refinement $r$ are called \emph{leaves}.
\end{definition}

\begin{remark}
The refinement map does not yet have an ordering on the children.    
\end{remark}
\begin{remark}
    If $|S_0| = 1$, it is a refinement space for a single coarse mesh element. The element is called \emph{root} element.
\end{remark}

\subsection{Discrete space-filling curves}
The ordering of all refined elements is achieved by discrete space-filling curve index.
We call $x$ \emph{ancestor} of $y$ if, for the correct choice of children, iterated application of $R_l$ results in $y$.
We call $y$ a \emph{descendant} of $x$.
Zero iterations are allowed, so $x$ is ancestor and descendant of itself.
Then an SFC-index needs to fulfill the following conditions:
\begin{definition}[Holke \cite{holke_scalable_2018}, Def. 3.13]
\label{def:SFCindex}
An \emph{SFC-index} is a map $I: S \longrightarrow \mathbb{N}_0$, with the following properties:
\begin{enumerate}[(i)]
    \item \label{item:injectivity} $I \times \ell : S  \rightarrow \mathbb{N}_0 \times \mathbb{N}_0$ is injective.
    \item \label{item:ancestor} $I(ancestor(e)) \leq I(e) \qquad \forall e\in S$
    \item \label{item:descendants} Let $s \in S$ be an element that is not a descendant of $e \in S$ with $I(s) > I(e)$. Then for all descendants $d$ of $e$, $I(s) > I(d)$.
\end{enumerate}
\end{definition}
Holke \cite{holke_scalable_2018}, Prop. 3.14 showed that any two leaves in a concrete refinement have different SFC-indices.
The SFC-index can be used to order refined elements and efficiently perform a binary search on the leaf elements of a concrete refinement.
It defines the space-filling curve.
The combination of refinement space and SFC-index are called \emph{scheme}.

The following definitions are based on an idea by Knapp et al. \cite{knapp_new}, who use this approach for their refinement scheme for pyramids.

The \emph{siblings} of an element are all elements with the same parent. 
The main idea is that introducing an order on each set of siblings results in an order of all elements in the refinement space.
We write $s_1<s_2$ if $s_1$ comes before $s_2$ in the ordering of siblings.
For $e,r \in S$, $r$ ancestor of $e$, we write $ancs[e,r)$ for the ancestors from $e$ (inclusive) to $r$ (exclusive).

The number of descendants $\numdesc{e}$ is defined as 
\begin{equation}
    \numdesc{e}=\begin{cases}
1, & \text{$e$ is leaf}, \\
\sum_{c\in children(e)}\numdesc{c},  & \text{else}.
\end{cases}
\end{equation}
For refinement tree with a single root element, the linearid is defined as
\begin{equation}
\label{eq:linearid}
linearid(e)=
\numdescsum{e}{root}
\end{equation}

Then the $linearid$ is an SFC-Index with consecutive values for the leaves.
This fact was implicitly used in \cite{knapp_space-filling_nodate, knapp_new}, but not proven, so we provide a proof in \autoref{sec:linearid} for completeness.

Since the linearid is consecutive on leaves, it can be used for determining partition bounds on a new uniform refinement, and is easily extendable to multiple coarse mesh elements, i.e. $|S_0|>1$.

\subsection{High-/Low-level interface}
\begin{figure}
    \includegraphics[width=\textwidth]{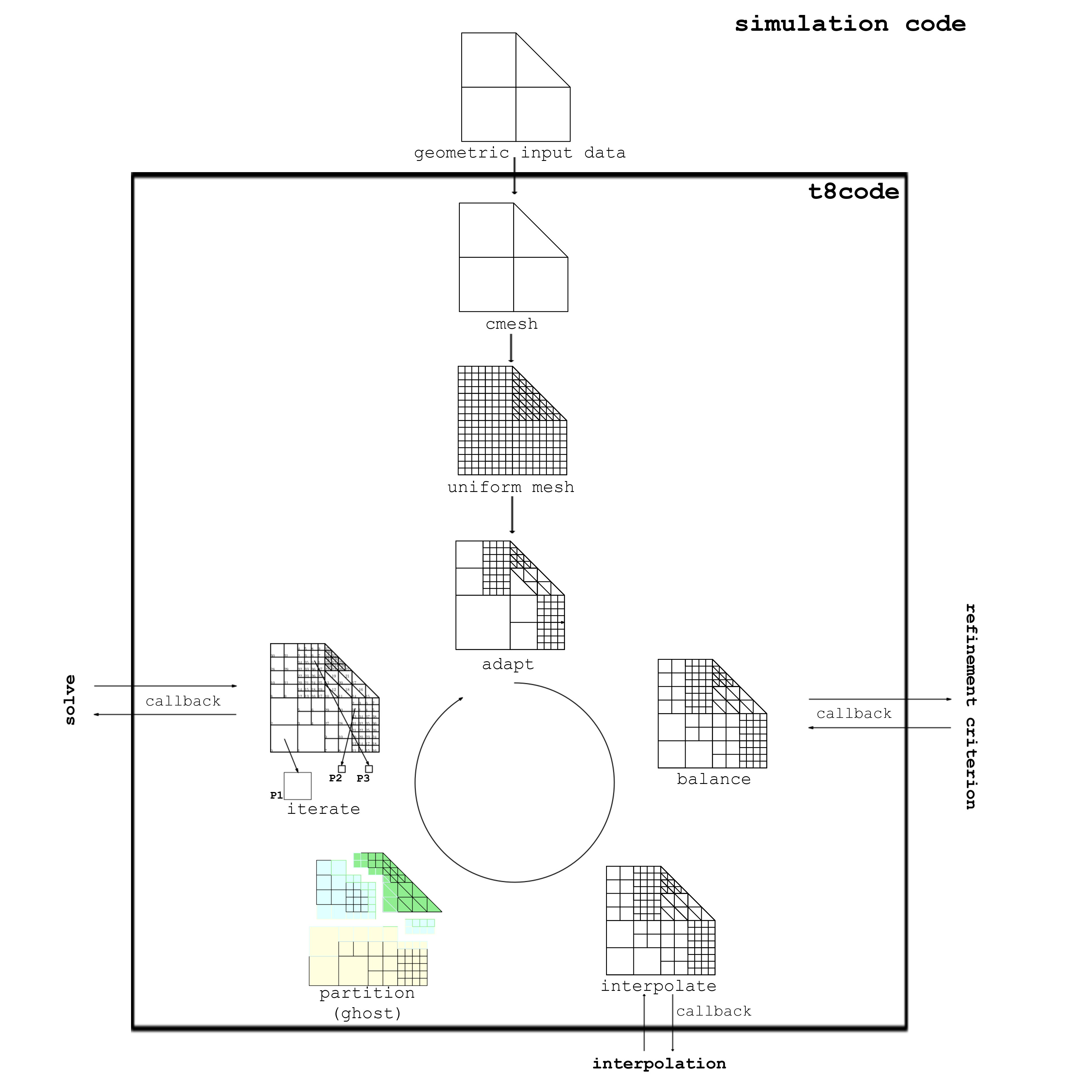}
    \caption{Typical workflow of a simulation using adaptive mesh refinement.}
    \label{fig:Flowchart}
\end{figure}
The authors in \cite{holke_t8code_2023} differentiate the high-level algorithms NEW, ADAPT, PARTITION, SEARCH, BALANCE and GHOST, that are used to manipulate a forest, and the low-level scheme interface functionality, that is used by the high-level algorithms to access information of the specific SFC.
\autoref{fig:Flowchart} gives a schematic overview of the typical AMR workflow.
This distinction between high- and low-level functionality is also evident in the \texttt{t8code} AMR library, enabling to implement SFC logic without affecting the high-level functionality.

In this paper, we concentrate on the hierarchical low level functionality needed for NEW, ADAPT, PARTITION and SEARCH. The SFC has advantageous properties for computing face, edge and vertex neighbors that are used for BALANCE and GHOST. These will be investigated in future work.

The most important low-level functions for hierarchical refinement are LEVEL, PARENT/CHILD/CHILDID, LINEARID, SUCCESSOR, ANCESTOR and NCA\\(nearest common ancestor).

NEW uses LINEARID to create the first element on each MPI rank.
Repeated applications of successor result in the initial partition of a uniform refined mesh.

ADAPT must determine whether a given set of elements constitutes a family to establish whether coarsening is possible. 
A sequence of consecutive elements along the SFC constitutes a family if the first element has \texttt{CHILDID} equal to zero and all remaining elements required to complete the sibling group have the same \texttt{LEVEL}.

PARTITION does not use any scheme information except for the size of the elements.

SEARCH starts with the nearest common ancestor of the first and last local element, and repeatedly splits the element according to the CHILDID of their ANCESTOR.

\subsection{Type-based refinement}
Many approaches to generate discrete SFCs, like the Hilbert curve or the more general class of space \textbf{f}illing, self-\textbf{a}voiding, self-\textbf{s}imilar and \textbf{s}imple(FASS) curves \cite{fracchia_synthesis_1989}, use type-based refinement to define the refinement space. FASS curves require more rigorous restrictions than a general type-based refinement. 
There, continuity of the limit of the discrete SFCs is guaranteed by avoiding self-intersections of the discrete SFCs.
For adaptive mesh refinement, we consider the discrete ordering on the refined elements implied by the SFC.

Therefore, our general definition of type-based refinement is as follows:
\begin{definition}[Type-based refinement]
A \emph{type-based refinement} is a tuple \\($T, \Omega, C$), where $T = \{t_j\}_{j \in M}$ is a finite set of allowed types with finite index set M,
and $\Omega = {\Omega_j}_{j \in M}$ and $C = {C_j}_{j \in M}$ are the corresponding sets of shapes and refinement parameters indexed by $M$.
For each $t_j \in T$, $\Omega_j \subset \mathbb{R}^d$ is a bounded closed shape for any $t_j \in T$. 
The children $C_{j}$ of the parent type $t_j$ are defined as the finite ordered set of refinement parameters $C_{j} = ((h_{j,0}, a_{j,0}, k_{j,0}), \dots, (h_{j,N_j-1}, a_{j,N_j-1}, k_{j,N_j-1}))$, 
where $N_j$ is the number of children of $t_j$.
$k_{j,i}$ is the type index of the $i^{th}$ child of $t_j$, i.e. $t_{k_{j,i}} \in T$ is the type of the child.
$h_{j,i} \in \mathbb{R}$ is the scaling factor and $a_{j,i} \in \mathbb{R}^d$ is the translation vector. 
The shape of the child is defined as
\begin{equation}
\Omega_{j,i} = h_{j,i} \Omega_{k_j} + a_{j,i} = \{h_{j,i} x + a_{j,i} | x \in \Omega_{k_j}\}.
\end{equation}
For a valid refinement, the child shape $\Omega_{j,i}$ needs to be contained inside of the shape of the parent: $\Omega_{j,i} \subseteq \Omega_{j}$. All children together need to cover the parent $\Omega_{j} = \bigcup_{i=0}^{N_j-1}  \Omega_{j,i}$.
Their interiors $\mathring{\cdot}$ are not allowed to overlap
\begin{equation}
   \mathring{ \Omega}_{j,i_1}  \cap \mathring{\Omega}_{j,i_2} = \emptyset \qquad \forall i_1,i_2 \in \{0,\dots,N_j-1\} ,i_1 \neq i_2.
\end{equation}
\end{definition}

\begin{remark}
The types used to represent each element can be chosen from arbitrary sets, later we see permutations and acyclic graphs chosen as types.
\end{remark}

\begin{remark}
Some approaches include an orthogonal matrix $A \in \mathbb{R}^{d\times d}$ into the set of children refinement parameters $C_j$. This often leads to fewer needed types, but makes geometry/topology evaluations considerably harder.
In order to simplify these computations, we disallow rotation and reflection and instead use more types.
\end{remark}

\begin{figure}
\begin{subfigure}[b]{.48\textwidth}
    \centering
    \includegraphics[width=\linewidth, page=1]{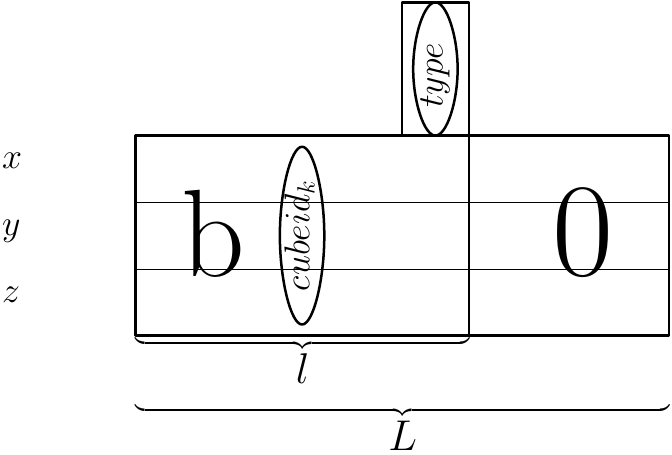}
    \caption{Each element in a scheme with scaling $h_i =1/2$ and anchors $a_i=\frac{1}{2}\sigma_i$ can be represented by binary numbers $b$, the level $l$ and the type at that level. The binary number $b$ is composed of the cubeids $\sigma$}.
    \label{fig:compact_representation_general}
\end{subfigure}
\hfill
\begin{subfigure}[b]{.48\textwidth}
    \centering
    \includegraphics[width=\linewidth, page=2]{Pictures/compact_compare.pdf}
    \caption{For the MFK curve, the compact representation can be used to compute the types at all levels efficiently. Thus, with the order imposed on the children, comparing two elements is equivalent to finding the first differing bit.}
    \label{fig:compact_compare}
\end{subfigure}
\caption{Compact representation of refined elements. By computing the type on all levels in constant time, two elements are easily compared.}
\label{fig:compact_representation}
\end{figure}

Then, as a composition of multiple scaling and transformation operations, with $H_l = \prod_{i=1}^l h_i$ and $b_l = \frac{1}{H_l}\sum a_iH_i$, each refined element can be written as 
\begin{equation}
    \Omega_{H_l,b_l,t} = H_l (b_l+\Omega^t) = \{x\in \mathbb{R}^d|\frac{x}{H_l}-b_l\in \Omega^t\}.
\end{equation}
The case where all $h_i=1/2$ and all $a_i=\frac{1}{2}\sigma_i$, with $\sigma \in \{0,1\}^d$ called $cubeid$, leads to a new, compacter representation of the refined elements, by using integers of fixed size instead of floats.
In particular, $H_l = 2^{-l} \text{ and } b_l = \sum_{i=1}^l 2^{l-i}\sigma_i$.
In that case, for $l \in \{0,\dots, L\}$, $b\in \{0, \dots, 2^l-1\}^d$ and $t\in T$, each refined element is represented by
\begin{equation}
\label{eq:coord_type}
    \Omega_{l,b,t}= \{x\in \mathbb{R}^n|2^l x-b\in \Omega^t\}.
\end{equation}
This can be compactly represented using integers as seen in \autoref{fig:compact_representation}.

For a type-based refinement space, the number of descendants can be computed efficiently by considering the type transition matrix.
\begin{definition}[Type transition matrix]
For a finite set $T = \{t_i\}_{i\in M}$ with enumeration of types $\pi:\{0,\dots, |M|-1\}\rightarrow M$, the type transition matrix $A\in \mathbb{Z}_0^{|M|\times|M|}$ collects in $A_{ij}$ the number of children of an element $e$ of type $t_{\pi(j)}$ that have type $t_{\pi(i)}$, i.e.
\begin{equation}
    \sum_{c\in children(e)} \mathbf{1}_{type(c)=t} = A_{\pi^{-1}(type(e)),\pi^{-1}(t)}.
\end{equation}
\end{definition}

\begin{definition}
For all $e\in S$ the number of descendants of type $t$ 
\begin{equation}
    \numdesc{e,t}=
\begin{cases}
1, & \text{$e$ is leaf and } type(e) = t, \\
\sum_{c\in children(e)}\numdesc{c,t},  & \text{else}.
\end{cases}
\end{equation}
\end{definition}

\begin{proposition}
Let $\pi$ be an enumeration of types, A the according type transition matrix and $\vec{e}_i$ the $i^{th}$ unit vector. Then
\begin{equation}
\numdesc{e,t} = \left(A^{L-level(e)} \vec{e}_{\pi^{-1}(type(e))}\right)_{\pi^{-1}(t)}.
\end{equation}
\end{proposition}
\begin{proof}
The number of elements at the next level can be expressed as an application of the transition matrix A to a vector containing the number of types at the current level.
The concatenation of identical linear maps then implies the representation as matrix exponentiation.
\end{proof}
\begin{corollary}
The total number of descendants is the sum
\begin{equation}
     \numdesc{e} = \sum_{t\in T} \numdesc{e,t} = (1 \dots 1) A^{L-level(e)} \vec{e}_{\pi^{-1}(type(e))}.
\end{equation}   
\end{corollary}
\begin{corollary}
    For schemes, in which all types have the same number of children, i.e. $ (1 \dots 1) \, A = c (1 \dots 1)$ for some  $c\in\mathbb{N}_+$, each element $e\in S$ has $numdesc(e) = c^{L-level(e)}$ descendants at level $L$.
\end{corollary}
\begin{remark}
If the scheme refines every element type into $2^d$ elements, the number of descendants at level $l$ is $2^{dl}$. The LINEARID is computed as the concatenation of $childids$.
\end{remark}
\begin{remark}
If the scheme refines types into different number of children,
a diagonalization approach is possibly.
This is especially helpful if the entries of the diagonal matrix are powers of $2$, see equation \eqref{eq:pyra_desc}.
\end{remark}

\subsection{Freudenthal-Kuhn triangulation}
\begin{figure}
    \centering
    \includegraphics[width=0.7 \linewidth]{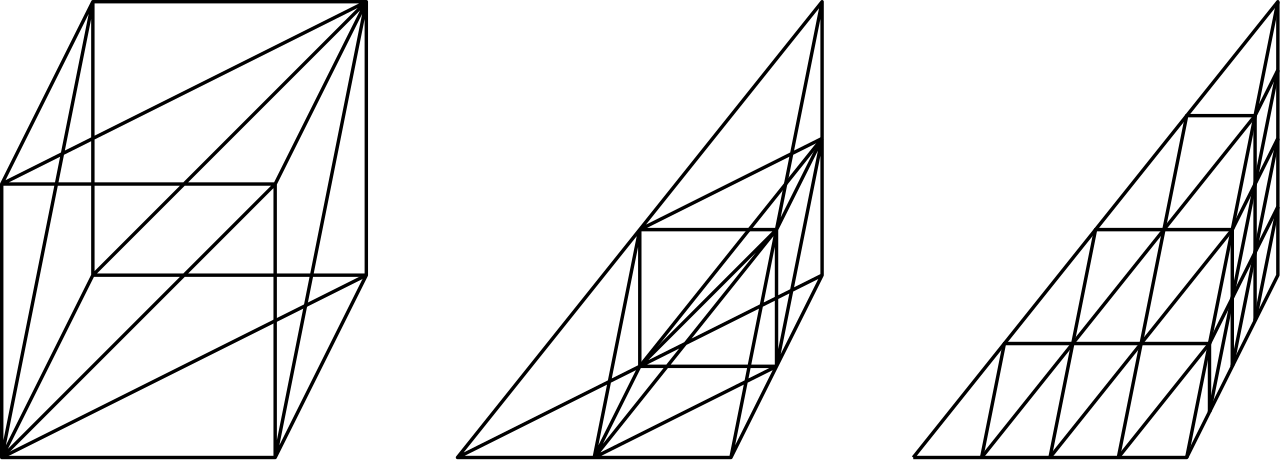}
    \caption{Cutting the hypercube with 3 hyperplanes $x=y, x=z, y=z$. Defining a root element $1\geq x \geq y \geq z \geq 0$. Recursively cut with parallels to coordinate axes and cutting planes to get a triangulation.}
    \label{fig:Freudenthal-Kuhn}
\end{figure}

Freudenthal \cite{freudenthal_simplizialzerlegungen_1942} and Kuhn \cite{kuhn_combinatorial_1960} independently devised a strategy to refine a hypersimplex element without degenerating elements.
They essentially subdivided the hypercube $[0,1]^d$ into simplices by cutting it with all hyperplanes $x_i = x_j$, see \autoref{fig:Freudenthal-Kuhn}.
They represented the occurring types by permutations, which also represent inequality chains.
\begin{equation}
    T^\pi = \left. \left\{ \sum_{i=1}^{d} \alpha_i e_{\pi(i)} \right| 1 \geq \alpha_1 \geq \dots \geq \alpha_d \geq 0 \right\}
\end{equation}
They demonstrated a simple way to determine the parent permutation of an element only based on the $cubeid$ and the child permutation.

Since we are interested in more general element shapes, we also allow the hypercube to be cut by a subset of the cutting planes.
While the whole set of cutting equations lead to a total order of the coordinates, a subset only leads to a partial order.
This partial order can be represented as a directed acyclic graph, defined in the next section.

The main idea of this paper then is to apply the proof of Freudenthal \cite{freudenthal_simplizialzerlegungen_1942} to a directed acyclic graph instead of a permutation.
This results in discrete SFCs for prismatic and pyramidal elements, that are conforming to the hypercube and simplex curve.
Additionally, it gives a unified basis for higher dimensional AMR.

\subsection{Graph theory basics}
Although graph theory is an extensive field, we only need basic definitions and results about orderings of directed graphs, so we repeat them here.
For a more detailed discussion, see \cite{diestel_graph_2025}
\begin{definition}
A \emph{graph} is a tuple $G=(V,E)$, with a set of \emph{vertices} $V$ and a set of \emph{edges} $E$.

For an \emph{undirected} graph, an edge consists of an unordered pair of vertices, for a \emph{directed graph}, an edge consists of an ordered pair of vertices.

An undirected graph is called \emph{acyclic}, if no path of distinct edges exist that returns to the start.

A directed graph is called acyclic, if no path of directed edges exists that returns to the start.

A \emph{topological ordering} of a directed graph is a map $o:V(G)\rightarrow\{0, \dots, |V(G)|-1\}$ with $(i,j)\in E(G)\Rightarrow o(i)>o(j)$

We call a directed acyclic graph a \emph{partial} ordering, as every acyclic graph can be topologically ordered \cite{diestel_graph_2025}.
A directed acyclic graph on the complete set of edges is a \emph{total ordering}.

We call the edges $g$ of a directed graph $(V(G),g)$ an \emph{orientation} of an undirected graph $G$, if for every $\{i,j\} \in E(G)$, exactly one of $(i,j)$ or $(j,i)$ is in g. We write $g \in O(G)$.

We write $AO(G)= \{g\in O(G)|(V(G),g) \, acyclic \}$ for the acyclic orientations of G.

\end{definition}

\section{MFK-curve}
\label{sec:new_sfc}
\begin{figure}
\begin{subfigure}[t]{0.24\linewidth}
    \centering
    \includegraphics[width=0.5\linewidth, page=1]{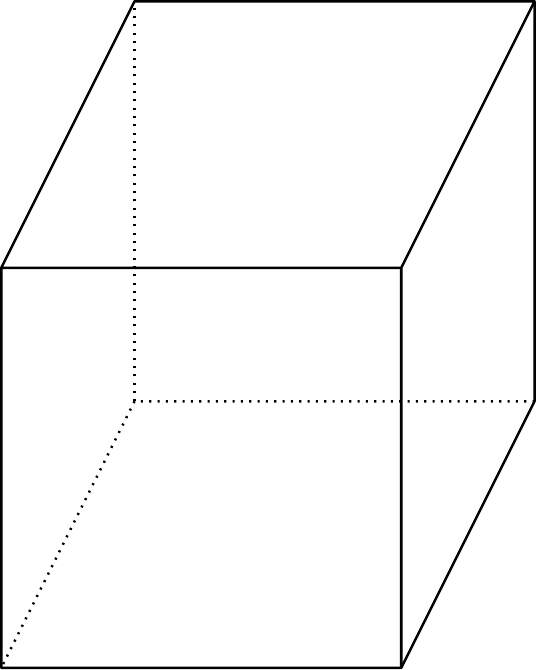}
    \caption{Hypercube with single type}
    \label{fig:no_cuts}
\end{subfigure}
\hfill
\begin{subfigure}[t]{0.24\linewidth}
    \centering
    \includegraphics[width=0.5\linewidth, page=2]{Pictures/cuts_3d.pdf}
    \caption{Hypercube cut with the plane $y=z$ to obtain 2 prisms}
    \label{fig:one_cut}
\end{subfigure}
\hfill
\begin{subfigure}[t]{0.24\linewidth} 
    \centering
    \includegraphics[width=0.5\linewidth, page=3]{Pictures/cuts_3d.pdf}
    \caption{Cut with $x=z$ to obtain 2 pyramids and 2 tetrahedra.}
    \label{fig:two_cuts}
\end{subfigure}
\hfill
\begin{subfigure}[t]{0.24\linewidth} 
    \centering
    \includegraphics[width=0.5\linewidth, page=4]{Pictures/cuts_3d.pdf}
    \caption{Finally cut with $x=y$ to obtain 6 tetrahedra.}
    \label{fig:three_cuts}
\end{subfigure}
\caption{The shapes of the types for 0 to 3 cutting planes.}
\label{fig:cuts_3d}
\end{figure}

We introduce a new refinement scheme that combines ideas from the Morton approach for saving refined elements in a 2:1 refinement, and the Freudenthal-Kuhn triangulation.
We call them Morton-Freudenthal-Kuhn (MFK) curves.

Freudenthal \cite{freudenthal_simplizialzerlegungen_1942} was first to use inequality chains to represent different simplices obtained by cutting the hypercube with the planes $x_i=x_j$.
For the full set of cutting planes, he represented these inequality as permutations.

The original approach is adapted by using different subsets of hyperplanes to cut an element to obtain new element types.
Since these refinement spaces for different element shapes fit together at the boundaries, it is perfectly suited for adaptive refinement of hybrid meshes.
A binary representation is used to store the elements in the refinement scheme, which enables fast access and makes calculations significantly faster. 
This approach enables refinement spaces for the common element shapes in 3D and is easily extendable to higher dimensions.

\subsection{Construction}
For the MFK-curve, an undirected graph $G$ on the coordinates ($V(G) =\{0, \dots, d-1\}$) is fixed.
The hypercube $[0,1]^d$ is cut with the hyperplanes $x_i = x_j$ for all $\{i,j\}\in G$.

The occurring types $T$ are the acyclic orientations of a graph, i.e. $T=AO(G)$.
The elements of $T$ are now graphs. They are denoted by $g$.
For $g\in T$, the shape of the type is: 
\begin{equation}
\label{eq:omegag}
\Omega_g = \{x\in[0,1]^d\, |\, x_i \geq x_j \quad \forall (i,j) \in g\}
\end{equation}

\begin{lemma}
For $T=AO(G)$ and $\Omega_g$ defined as in equation \eqref{eq:omegag}:
    \begin{enumerate}
        \item $\mathring{\Omega}_g \neq \emptyset, \, for \, g\in T$
        \item $\bigcup_{g\in T} \Omega_g = [0,1]^d$
        \item $\mathring{\Omega}_{g_1} \cap \mathring{\Omega}_{g_2} = \emptyset, \, for\, g_1, g_2 \in T, g_1\neq g_2 $
    \end{enumerate}
\end{lemma}
\begin{proof}
    \begin{enumerate}
        \item The interior is given by $\mathring{\Omega}_g = \{x\in(0,1)^d \,|\, x_i > x_j \quad \forall (i,j) \in g\}$.
        Construct a topological order $o$ according to the directed graph $g$. We scale down the ordering so that each $x_i=\frac{2o(i)-1}{2d}\in (0,1)$. The inequalities from the topological ordering are preserved and $x\in \mathring{\Omega}_g$.
        \item For $x\in [0,1]^d$ and $\{i,j\}\in g$, check if $x_i>x_j, x_i<x_j$ or $x_i=x_j$.
        In the inequality cases, add $(i,j)$ or $(j,i)$ respectively.
        The other edges can be in either direction to fulfill that $x_i =x_j$. It still has to be shown that there exists an acyclic graph.
        Construct a topological ordering for the incomplete directed graph, and orient the last edges consistent with the topological ordering to obtain an orientation $g$. Then $x\in \Omega_g$.
        \item There are $i$ and $j$ such that $(i,j) \in g_1$ and $(j,i)\in g_2$. Thus $x \in \mathring{\Omega}_{g_1} \Rightarrow x_i>x_j$ and $x \in \mathring{\Omega}_{g_2} \Rightarrow x_j>x_i$.
        Therefore $x\in\mathring{\Omega}_{g_1} \cap \mathring{\Omega}_{g_2}$ needs to fulfill $x_i>x_j>x_i$ which is a contradiction and $\mathring{\Omega}_{g_1} \cap \mathring{\Omega}_{g_2} = \emptyset$.
        
    \end{enumerate}
\end{proof}

One natural way to encode these types is to use one bit for each graph edge orientation.
This leads to a slight overhead in higher dimensions, as the number of invalid, i.e. cyclic orientations grows.
But for all practical cases, this leads to a compact representation of the type and enables faster access.
In 6 dimensions for example, encoding the types of a simplex in that way leads to $\binom{6}{2} = 15$ graph edges and therefore 15 bits, which fit into 2 bytes.
There are $6! = 120$ permutations, meaning you would need at least 7 bits to encode a type. 
This difference is irrelevant compared to the $197=6*32+5$ bits needed to store coordinate and level, since we only store the type at the most refined level.
In 3 dimensions, 3 bits is the minimal amount to encode the $3!=6$ types.

\begin{figure}
    \centering
    \includegraphics[width=0.8\linewidth]{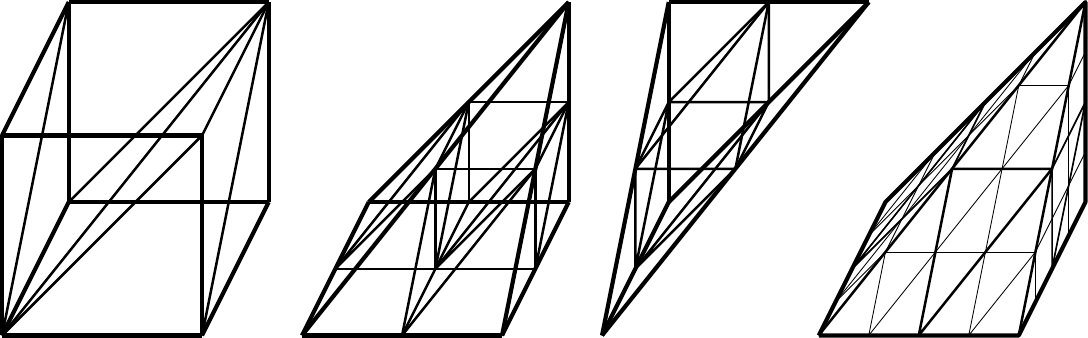}
    \caption{left: The cube is cut with the planes $x=z$ and $y=z$. middle: A pyramidal and tetrahedral element are refined once in this scheme. Pyramids refine into 6 pyramids and 4 tetrahedrons. Tetrahedrons refine into 2 pyramids and 4 tetrahedrons. Right: Level 2 Refinement of a pyramidal root element. It contains 44 pyramids and 40 tetrahedrons.}
    \label{fig:pyramid-refinement}
\end{figure}

The graph-based type definition is used to construct a type-based refinement with scaling $1/2$.
The types are additionally cut with the hyperplanes $x_i = 1/2$ and $x_i = x_j \pm 1/2$ for $(i,j)\in g$. 
Then using \eqref{eq:coord_type} each element $\Omega_{1,\sigma,g} = \{x\,|\,2^1 x-\sigma \in \Omega_g\}$ in the level 1 refinement of the cube is part of exactly one element of the level 0 refinement.

\begin{theorem}
Let G be an undirected graph, $g\in AO(G)$ and cubeid $\sigma \in \{0,1\}^d$, define $g_P(\sigma, g)$ as an orientation of G, by giving each graph edge $\{i,j\}$ an orientation in the following way:
\begin{equation}
\label{eq:def_parenttype}
    \left(i,j\right) \in g_P(\sigma,g) 
    \iff 
    \left(\{i,j\}\in G \wedge \sigma_i > \sigma_j \right) \vee \left((i,j)\in g \wedge \sigma_i = \sigma_j \right).
\end{equation}
Then $g_P$ is acyclic and $\Omega_{1,\sigma,g}\subseteq \Omega_{g_P(\sigma,g)}$.
\end{theorem}
\begin{figure}
    \centering
    \includegraphics[page=1, width= 0.5\linewidth]{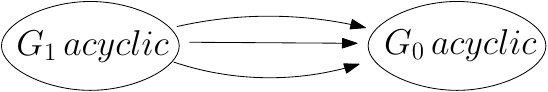}
    \caption{The orientation $g_p$ is acyclic, as each component is acyclic and all edges between $G_1$ and $G_0$ are oriented the same direction.}
\label{fig:acyclic}
\end{figure}

\begin{figure}
\begin{subfigure}[b]{.48\textwidth}
    \centering
    \includegraphics[page=1, width= \linewidth]{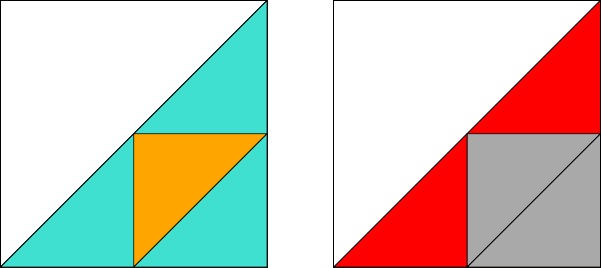}
    \caption{parent (ancestor at level difference 1)}
    \label{fig:parenttype}
\end{subfigure}
\hfill
\begin{subfigure}[b]{.48\textwidth}
    \centering
    \includegraphics[page=1, width= \linewidth]{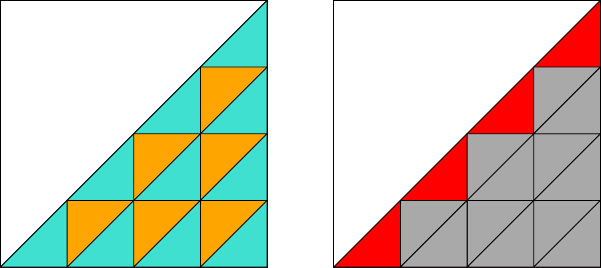}
    \caption{ancestor at level difference 2}
    \label{fig:ancestortype}
\end{subfigure}
    \caption{Visualization of the regrouping of cases.
    left: $\mathcolor{turquoise}{\left((i,j)\in g \wedge \sigma_i \geq \sigma_j \right)} \vee \mathcolor{orange}{\left((j,i)\in g \wedge \sigma_i > \sigma_j \right)}$, 
    right:$\mathcolor{darkgray}{\left(\{i,j\}\in G \wedge \sigma_i > \sigma_j \right)} \vee \mathcolor{red}{\left((i,j)\in g \wedge \sigma_i = \sigma_j \right)}$}
\label{fig:typededuction}
\end{figure}

\begin{proof}
To determine the orientation $g_P$, the graph $G$ is split into two components $G_0$ and $G_1$ according to the cubeid:
\begin{equation}
    i\in G_j \iff \sigma_i = j
\end{equation}
For $g_p$, all edges that are completely contained within one of these components maintain their orientation from $g$.
All edges that have one vertex in each component are oriented from $G_1$ to $G_0$.
The resulting orientation is acyclic, since $G_0$ and $G_1$ are acyclic, and a closed path cannot cross components, as there is no edge going back from $G_0$ to $G_1$.

Now we show that $\Omega_{1,\sigma,g}\subseteq \Omega_{g_P(\sigma,g)}$.
Consider $x\in \Omega_{1,\sigma,g}$ and $(i,j)\in g$:
\begin{equation}
\label{eq:inequality_chain}
    1\geq 2x_i-\sigma_i\geq 2x_j - \sigma_j \geq 0.
\end{equation}
We look at two cases.
In the first case, $\sigma_i\geq \sigma_j$.
Adding this inequality to \eqref{eq:inequality_chain} ultimately results in $x_i\geq x_j$, therefore $(i,j) \in g_P(\sigma, g)$.
In the second case, $\sigma_i < \sigma_j$. 
Due to the integrality of $\sigma$ this inequality can be made sharp: $\sigma_i+1 \leq \sigma_j$.
By rearranging both ends of \eqref{eq:inequality_chain}, we get $2x_j\geq \sigma_j\geq\sigma_i + 1 \geq 2x_i$, therefore  $(j,i) \in g_P(\sigma, g)$.

Similar inequality chains with opposite direction are obtained for $(j,i) \in g$.
This exhausts all cases and shows:
\begin{equation}
    \left(i,j\right) \in g_P(\sigma,g) 
    \iff
    \left((i,j)\in g \wedge \sigma_i \geq \sigma_j \right) \vee \left((j,i)\in g \wedge \sigma_i > \sigma_j \right).
\end{equation}
By regrouping cases this is equivalent to the original definition of $g_P$, see \autoref{fig:parenttype}. 
\end{proof}

This process results in a set of children for each \emph{parenttype} $g_P$, where each child is identified by their cubeid $\sigma$ and \emph{childtype} $g$.
In order to fit this into the type-based refinement framework, an ordering on the children is missing.

This ordering is achieved by combining an ordering on the cubeids with an ordering on the types.
The ordering on the cubeids is the standard Z-order.
For the ordering on the types, we identify each edge in $G$ with a bit of the binary number representing the type. The orientation of the edge in the roottype orientation is set to value 0.
This leads to an integer number for each type, with some possible gaps due to cyclic orientations.
We get an ordering on all types by ordering their binary representations.

\begin{figure}
\begin{subfigure}[T]{0.32\linewidth}
\centering
\parbox[t][5cm][t]{0.8\linewidth}{
    \centering
    \includegraphics[page=1,width=0.8\linewidth]{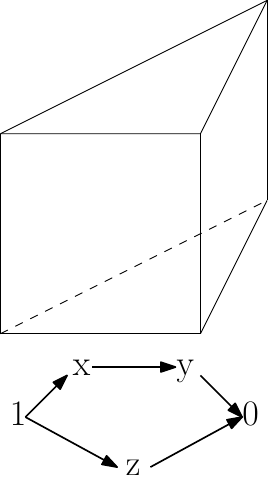}
    \vspace{0pt plus 1filll}
}
    \caption{Prism}
    \label{fig:inequality_prism}
\end{subfigure}
\hfill
\begin{subfigure}[T]{0.32\linewidth}
\centering
\parbox[t][5cm][t]{0.8\linewidth}{
    \centering
    \includegraphics[page=2,width=0.8\linewidth]{Pictures/inequality_graph_below.pdf}
    \vspace{0pt plus 1filll}
}
    \caption{Pyramid}
    \label{fig:inequality_pyramid}
\end{subfigure}
\hfill
\begin{subfigure}[T]{0.32\linewidth}
\centering
\parbox[t][5cm][t]{0.8\linewidth}{
    \centering
    \includegraphics[page=3,width=0.8\linewidth]{Pictures/inequality_graph_below.pdf}
    \vspace{0pt plus 1filll}
}
    \caption{Tetrahedron}
    \label{fig:inequality_tet}
\end{subfigure}
\caption{The root types for 1 up to 3 cutting planes and their inequality graphs in 3D. The directed graphs are enhanced with edges from 1 and to 0 to indicate the hypercube boundaries.}
\label{fig:inequality_graphs}
\end{figure}

In \autoref{fig:inequality_graphs} we see the root elements in three dimensions for zero to three cutting equations.
Here for clearer representation, the directed graphs $g$ were extended with edges from a new vertex $1$ to all vertices with indegree 0 and edges to a new vertex $0$ from all vertices with outdegree 0.
These edges represent the necessary hypercube inequalities.

Contrary to \autoref{fig:one_cut}, the hypercube is cut with $x=y$ to obtain the same ordering of children as the current implementation for prisms in \texttt{t8code}.

\begin{figure}
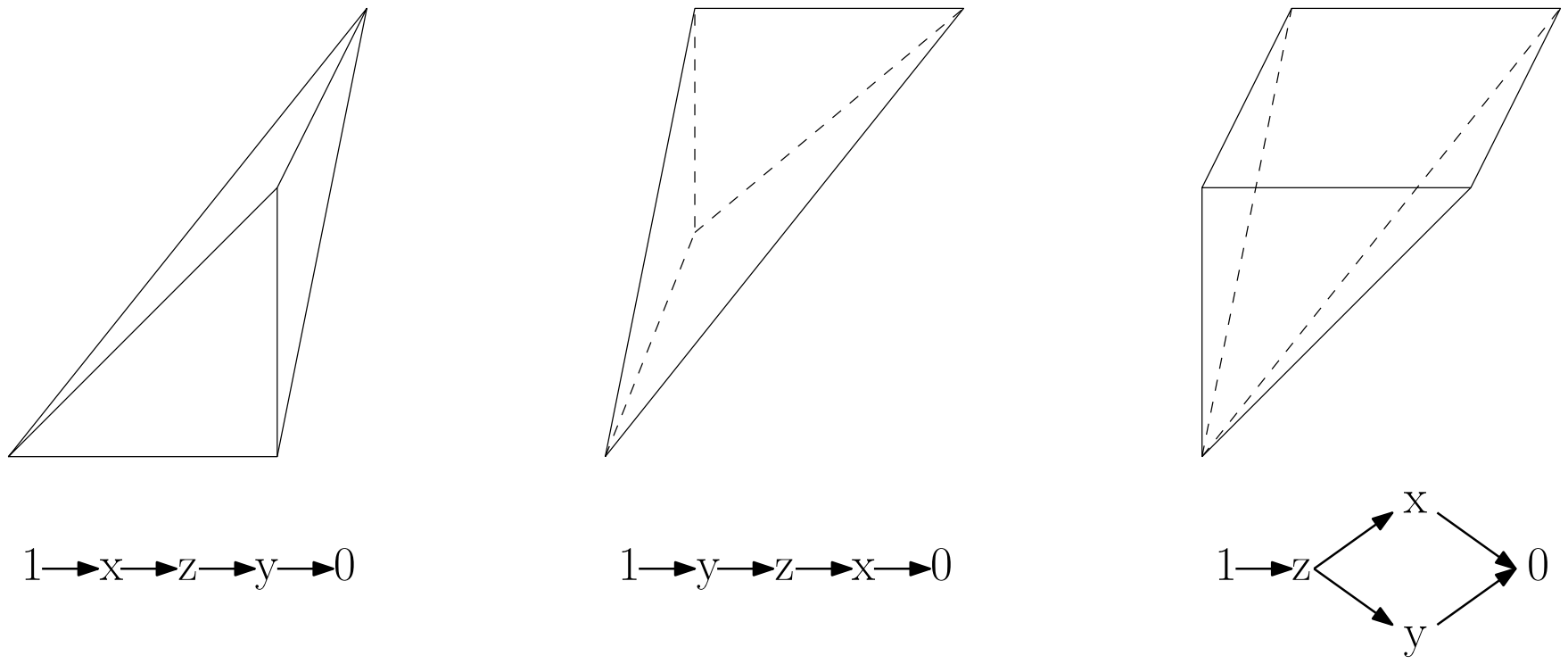

\begin{subfigure}[T]{0.32\linewidth}
\centering
\parbox[t][5cm][t]{0.8\linewidth}{
    \centering
    \includegraphics[page=2,width=0.8\linewidth]{Pictures/pyramid_types.pdf}
    \vspace{0pt plus 1filll}
}
    \caption{Tetrahedron, type 1}
    \label{fig:pyra_types1}
\end{subfigure}
\hfill
\begin{subfigure}[T]{0.32\linewidth}
\centering
\parbox[t][5cm][t]{0.8\linewidth}{
    \centering
    \includegraphics[page=3,width=0.8\linewidth]{Pictures/pyramid_types.pdf}
    \vspace{0pt plus 1filll}
}
    \caption{Tetrahedron, type 2}
    \label{fig:pyra_types2}
\end{subfigure}
\hfill
\begin{subfigure}[T]{0.32\linewidth}
\centering
\parbox[t][5cm][t]{0.8\linewidth}{
    \centering
    \includegraphics[page=4,width=0.8\linewidth]{Pictures/pyramid_types.pdf}
    \vspace{0pt plus 1filll}
}
    \caption{Pyramid, type 3}
    \label{fig:pyra_types3}
\end{subfigure}
\caption{The 3 types other than the roottype (see \autoref{fig:inequality_pyramid}) that occur in the pyramid refinement in order.}
\label{fig:pyra_types}
\end{figure}

In \autoref{fig:pyra_types}, the remaining types for the pyramid refinement are displayed.
Their order is determined by an order of the graph edges.
The choice of $y\geq z$ corresponding to the bit with value 1, and $x\geq z$ corresponding to the bit with value 2 gives the ordering from \autoref{fig:pyra_types}.

\begin{table}[htbp]
\centering

\setlength{\tabcolsep}{4.5pt}      %
\renewcommand{\arraystretch}{1.05} %

\begin{tabular}{c*{10}{c}}
\toprule
& \multicolumn{10}{c}{\textit{childid}} \\
\cmidrule(lr){2-11}
\shortstack{parent\\type} 
& 0 & 1 & 2 & 3 & 4 & 5 & 6 & 7 & 8 & 9 \\
\midrule
0 & $(0,0)$ & $(1,0)$ & $(1,2)$ & $(2,0)$ & $(2,1)$ & $(3,0)$ & $(3,1)$ & $(3,2)$ & $(3,3)$ & $(7,0)$ \\
1 & $(0,1)$ & $(1,1)$ & $(1,3)$ & $(5,0)$ & $(5,1)$ & $(7,1)$ &  &  &  &  \\
2 & $(0,2)$ & $(2,2)$ & $(2,3)$ & $(6,0)$ & $(6,2)$ & $(7,2)$ &  &  &  &  \\
3 & $(0,3)$ & $(4,0)$ & $(4,1)$ & $(4,2)$ & $(4,3)$ & $(5,2)$ & $(5,3)$ & $(6,1)$ & $(6,3)$ & $(7,3)$ \\

\bottomrule
\end{tabular}
\caption{$(cubeid, childtype)$ for all children of the possible $parenttypes$ in order.}
\label{tab:pyra_children}

\end{table}

Combining the ordering of the cubeids and types results in an ordering of the children for each parenttype. For example in the pyramid case, the map \\
$($parenttype, childid$)\rightarrow($childtype, cubeid$)$ is given by \autoref{tab:pyra_children}.
Therefore the MFK-curve is a discrete SFC with linearid given by \eqref{eq:linearid}.

\begin{remark}
    
For up to 3 dimensions, all schemes except the scheme with 2 cutting planes involving pyramids and tetrahedra are regular, i.e. all elements have $2^{d}$ children.
For the pyramid scheme, the type transition matrix has the following form:
\begin{equation}
\label{eq:pyra_desc}
    A =
\begin{pmatrix}
5 & 1 & 1 & 1\\
2 & 4 & 0 & 2\\
2 & 0 & 4 & 2\\
1 & 1 & 1 & 5
\end{pmatrix}
\end{equation}
With diagonalization, the number of descendants of an element with pyramid shape is $\frac{1}{3} (4\cdot8^l - 2^l)$ and the number of descendants of an element with tetrahedral shape is $\frac{1}{3} (2\cdot 8^l + 2^l)$. The integer powers can be computed using bitshifts, having only the division by three as an expensive operation.
\end{remark}
\subsection{Ancestor computation}
The process from above can be extended to compute ancestor types:
\begin{theorem}
For $g$ acyclic orientation of $G$ and $b \in \mathbb{Z}^d$, define $g_P(b, g)$ as an orientation of G by extending the definition in \eqref{eq:def_parenttype}.
Then $g_P$ is acyclic and for $k\leq l$ and $b = 2^{l-k}\overline{b}+\tilde{b}$ with $\tilde{b} \in \{0,\dots,2^{l-k}-1\}^d, \overline{b}\in \{0,\dots,2^k-1\}^d$ we have
\begin{equation}
    \Omega_{l,2^{l-k}\overline{b}+\tilde{b},g} \subseteq \Omega_{k,\overline{b},g_P(\tilde{b},g)}.
\end{equation}
\end{theorem}

\begin{proof}
    The strategy for showing that $g_P(\tilde{b}, g)$ is acyclic is similar to the proof for the parent, but G is split into components $G_i$ with same value $\tilde{b}_i$.
    For each edge $(i,j)\in g_P(\tilde{b},g), \tilde{b}_i\geq \tilde{b}_j$.
    Thus, a cycle could only exist within a single component $G_i$.
    But the edges within a component have the same orientation as in $g$.
    Therefore, there is no cycle inside a single component and $g_P$ is acyclic.

To show the set inclusion, we also take a similar approach to the parent type computation.
Let $x \in \Omega_{l,b,g}$ and $(i,j)\in g$. This implies $1 \geq 2^l x_i - b_i \geq 0$ and $2^{l-k} \geq \tilde{b}_i+1 \geq 2^l x_i - 2^{l-k}\overline{b}_i \geq \tilde{b}_i \geq 0$.
Therefore $\Omega_{l,b,g}$ is inside the cube of level $k$ anchored at $\overline{b}$.
Furthermore, for $(i,j) \in g$ the type equation can be written as $2^lx_i-b_i \geq 2^l x_j - b_j$.

We consider two cases.
In the first case, $\tilde{b}_i \geq \tilde{b}_j$.
Adding  $\tilde{b}_i \geq \tilde{b}_j$ to the type equation results in $2^lx_i - 2^{l-k}\overline{b}_i \geq 2^lx_j - 2^{l-k}\overline{b}_j$. Therefore $2^k x_i - \overline{b}_i \geq 2^k x_j - \overline{b}_j$ and $(i,j) \in g_P(g,\tilde{b})$.

In the second case, $\tilde{b}_i < \tilde{b}_j$.
Because we are dealing with integers, $\tilde{b}_i  + 1 \leq \tilde{b}_j$.
Then  $2^l x_j - 2^{l-k}\overline{b}_j \geq  \tilde{b}_j \geq \tilde{b}_i + 1 \geq 2^lx_i - 2^{l-k}\overline{b}_i \Rightarrow 2^k x_j - \overline{b}_j \geq 2^k x_i - \overline{b}_i \Rightarrow  (j,i) \in g_P(g,\tilde{b})$.

Thus, we can write
\begin{equation}
    (i,j)\in g_P(g,\tilde{b}) \iff \left( \left( i,j\right) \in g \,\wedge\,  \tilde{b}_i \geq \tilde{b}_j\right) \vee \left( \left( j,i\right) \in g \,\wedge\,  \tilde{b}_i > \tilde{b}_j\right),
\end{equation}
which is equivalent to our earlier definition of $g_P$ by regrouping cases as before, see \autoref{fig:ancestortype}.
\end{proof}
Therefore, the ancestor type of an element can be efficiently computed.

\begin{remark}
We also see that the parent type only depends on the last bit of the coordinate representations, i.e. the $cubeid$, as well as the childtype.
Hence, this information can be precomputed and saved in a lookup table.
\end{remark}

\subsection{Bitoperations}
In the following subsection the efficient computation of the types of all ancestors is demonstrated. 
It is included in this paper because its proof relies on concepts introduced in the present theoretical development and is therefore most naturally placed here. 
We will investigate practical implications for algorithmic performance of NCA, SUCCESSOR and COMPARE in subsequent work.
The implementation used for benchmarks in \autoref{sec:results} employs standard recursive algorithms for NCA and SUCCESSOR and the linearid for COMPARE. 

These functions profit from the types at all levels being available.
Therefore, we will show that the specific representation used in the MFK curve also allows for a fast computation of all ancestor types in a level-independent way.

We fix a graph edge $\{i,j\}$ with root orientation $(i,j)$.
The orientation of $\{i,j\}$ in $g_P$ only depends on the given orientation of the graph edge in $g$ and the two anchor coordinates $b_i, b_j \in \{0, 2^l-1\}$.
Since we broke down the situation to 2 dimensions, we denote with $\firstvar$ and $\mathsf{y}$ the binary representations of $b_i$ and $b_j$.
More explicitly, $b_i=\sum_{n=0}^{l-1} 2^n \firstvar_n$ and $b_j=\sum_{n=0}^{l-1} 2^n \secondvar_n$, with 
$\firstvar_n, \secondvar_n \in \{0,1\}$. Equivalently, $\firstvar_n$ and $\secondvar_n$ contain the $i^{th}$ and $j^{th}$ bit of the cubeid at level $l-n$.

We define a similar series $\typevar _n, 0\leq n\leq l $, collecting the orientation of the graph edge $\{i,j\}$ in the type at level $l-n$, i.e. being $0$ if the orientation at that level equals the root orientation $(i,j)$ and $1$ if it equals $(j,i)$.

Then, due to the parent relation in equation \eqref{eq:def_parenttype}, the orientation of the graph edge can directly be determined if the corresponding bits in the $cubeids$ at that level are not equal, and it is the same as the orientation in the child type, if the bits in the $cubeids$ are equal.

\begin{equation}
    \typevar_{n+1} = 
    \begin{cases}
0 & \text{if } \firstvar_n < \secondvar_n \\
\typevar_n & \text{if }\firstvar_n = \secondvar_n \\
1 & \text{if } \firstvar_n > \secondvar_n
\end{cases}
\end{equation}

This recursive definition is similar to an addition operation, as it uses two input bits and sometimes a carry bit from the operation before.
This relation can be formalized:
\begin{definition}
    Let the series $\equalvar$ representing \emph{equal bits}, $\forcedvar$ representing \emph{forced bits}, $\carryvar$ representing the \emph{carry bit}, and $\sumvar$ representing the \emph{sum bit} be defined as
    \begin{equation}
    \begin{split}
    \label{eq:bits}
        \forcedvar_{n+1} &= \mathbbm{1}_{(\firstvar_n > \secondvar_n)}, \qquad \qquad \,\, \forcedvar_0 = \typevar_0,
        \qquad \qquad \equalvar_n = \mathbbm{1} _{(\firstvar_n = \secondvar_n)}, \\
        \carryvar_{n+1} &= \mathbbm{1}_{(\carryvar_n + \forcedvar_n + \equalvar_n \geq 2)},   \qquad \carryvar_0 = 0,
        \;\qquad\qquad \sumvar_n = (\carryvar_n + \forcedvar_n + \equalvar_n) \,mod\;2.
    \end{split}    
    \end{equation}    
\end{definition}
\begin{theorem}
Let $\carryvar$ and $\forcedvar$ be defined by \eqref{eq:bits}. Then, we have:
    \begin{equation}
        \carryvar_n + \forcedvar_n = \typevar_n \in \{0,1\}
        \qquad \text{ and } \qquad 
    \typevar_n
        = \begin{cases}
            \sumvar_n & \text{if } \equalvar_n=1,\\
            1-\sumvar_n & \text{if } \equalvar_n=0.
        \end{cases}
    \end{equation}
\end{theorem}
\begin{proof}
    The first part is proved using induction. For the base case, $\carryvar_0 + \forcedvar_0 = 0 + \typevar_0 \in \{0,1\}$. 
    For the induction step, 
    \begin{equation}
        \carryvar_{n+1}+\forcedvar_{n+1}= \mathbbm{1}_{\typevar_n + \equalvar_n \geq 2} + \mathbbm{1}_{\firstvar_n > \secondvar_n} =\begin{cases}
            \typevar_n & \text{if } \equalvar_n = 1 \\
            \mathbbm{1}_{\firstvar_n > \secondvar_n} & \text{if } \equalvar_n = 0
        \end{cases} = \typevar_{n+1}.
    \end{equation}
    The second part is a reformulation of $\sumvar_n = (\typevar_n + \equalvar_n) \,mod\;2$, using $\sumvar_n, \typevar_n, \equalvar_n \in \{0,1\}.$
\end{proof}
Now $\carryvar$ and $\sumvar$ denote the carry and sum bits in the binary representation of a sum operation.
Hence, writing 
$\bxor$ for bitwise XOR, 
$\band$ for bitwise AND, 
$\bnot$ for bitwise NEGATION, and 
$\bor$ for bitwise OR, we can compute the type integer directly from the integer representations of $\firstvar, \secondvar$ and the typebit $\typevar_0$:
\begin{equation*}
\equalvar = \bnot (\firstvar \,\bxor\, \secondvar)\qquad
\forcedvar = 2 (\bnot \firstvar \band \secondvar) \,|\, \typevar_0  \qquad
\sumvar = \forcedvar + \equalvar \qquad
\typevar = \sumvar \,\bxor\, \equalvar
\end{equation*}

\section{Results}
\label{sec:results}
We check the correctness and performance of this new SFC (also called \emph{standalone scheme} in \texttt{t8code}, because it doesn't have dependency on other libraries) for the hierarchical high-level algorithms.
A uniform mesh is constructed with NEW, then for each local element a particle is created in the midpoint of the element.
Next we SEARCH for all local particles.
We flag elements that possess a particle. 
Finally, we ADAPT all flagged elements and PARTITION the mesh.
This cycle is repeated for the old implementation (also called \emph{default scheme}).

These benchmarks are performed on the CARO \cite{CARO} cluster.
It has 1344 EPYC 7702 nodes with 2 sockets and 64 cores each, with a clock frequency of 3.35Ghz. Each socket has 8 memory channels.

\subsection{Method}
We perform weak and strong scaling over a range from $1$ to $2^{15}$ MPI ranks.
A minimal and maximal number of elements per MPI rank is prescribed, here $2^{9}$ and $2^{26}$. 
Below the minimum, the effort per core is too low, and above the maximum, the memory is not sufficient. 

In detail, for each implementation and element shape, a separate job script is generated for each rank count. 
In these job scripts, a minimum and maximum level is determined. For each level in between, the setup is executed 21 times, but we drop the first entry, because it has the most variation. 
Then the average total and component timing of these 20 runs is computed.

\begin{remark}{(Expected weak and strong scaling of SEARCH)}
The runtime of the search algorithm mainly depends on the number of executed queries. For regular uniform refinement (numChildren=$2^d$) up to level l and $p=2^k$ processes, each process owns $2^{dl-k}$ elements. 
Then each search point experiences $2^d \lceil \frac{dl-k}{d} \rceil$ queries. 

Therefore, when increasing the level by $1$ while simultaneously increasing the number of processes by a factor of $2^d$, the total amount of elements per MPI rank, as well as the number of queries per element does not change. Hence, we expect perfect weak scaling for the SEARCH algorithm.

On the other hand, increasing the number of processes by a factor of $2^d$ while maintaining the level, results in a reduction of the number of queries by a factor of  $  \frac{1}{2^{d}}\left( 1-\frac{1}{ \lceil \frac{dl-k}{d} \rceil} \right) < 2^{-d}$. Thus, we expect more than perfect strong scaling for the SEARCH part.
\end{remark}

\begin{remark}{(Scaling barrier for AMR)}
We do not expect perfect scaling for the ADAPT, NEW and PARTITION algorithms, as they need to recompute global offset arrays.
These computations include an MPI Allgather call as well as a local scan.
The local scan increases in complexity when increasing the number of processes, therefore in the long run destroying scalability.
\end{remark}

\begin{remark}{(MPI challenges)}
Occasional anomalies in runtime were observed due to hardware variability on the cluster (the 'straggler problem' \cite{yu_straggler_2020}). These outliers were excluded from the average to reflect typical performance.
These irregularities occurred for the old and new implementations.
\end{remark}

\subsection{Runtime}
In \autoref{tab:improvement}, we show the average improvement for each of the algorithms for the standalone scheme compared to the default scheme, as well as the AMR algorithms NEW, ADAPT, PARTITION combined.
The average improvement is computed from the highest level for processor range $2^4$ to $2^{10}$.
For the pyramid, the default scheme has more descendants than the standalone scheme. 
Therefore, we also give an adjusted improvement, where the improvement is computed per element.

The standalone scheme is faster for every element type and algorithm. 
The tetrahedron has the smallest improvement, as the size of the elements is 16 bytes for both implementations.
Hence, the improvement mostly stems from compiler optimizations.

For the other elements, the improvement in an AMR cycle is between $30 - 40 \%$.
This stems mostly from the reduced element size as well as faster PARENT/CHILD functionality.
Partition does not use any scheme functionality except the size of the elements in order to perform a memory copy.
All of its improvement therefore stems from the element size, which is 16 bytes for all 3D elements for the default scheme and 24, 16, 20 and 20 bytes for the hex, tet, pyra and prism scheme respectively.
For hexahedra, tetrahedra, and prisms, the improvements of 0.27, 0.00 and 0.12 are close to the theoretical improvement of $1/3, 0, 1/6$. For pyramids, the adjusted improvement is around $1/3$.

The improvement in SEARCH is around $5\%$ with an outlier for prisms, which have additional overhead in their old implementation as a Cartesian product of a line segment and a triangle.

As the computational load for SEARCH dominates the application, the improvement for the total application is between $6\%$ and $14\%$.

\begin{table}[h]
  \centering
  \caption{relative runtime improvement for all 3D geometries and the adjusted improvement for pyramids}
  \label{tab:improvement}
\begin{tabular}{lcccccc}
\hline
Geometry & Total & Amr & New & Refine & Partition & Search \\
\hline
cube & 0.07 & 0.30 & 0.22 & 0.33 & 0.27 & 0.04 \\
tetrahedron & 0.06 & 0.07 & 0.17 & 0.12 & 0.00 & 0.06 \\
prism & 0.14 & 0.32 & 0.44 & 0.42 & 0.12 & 0.12 \\
pyramid & 0.38 & 0.58 & 0.71 & 0.60 & 0.53 & 0.33 \\
pyramid,adj & 0.10 & 0.40 & 0.59 & 0.43 & 0.32 & 0.04 \\
\hline
\end{tabular}

\end{table}

\begin{figure}[p]
\begin{subfigure}{\textwidth}
    \centering
    \includegraphics[width=0.85\textwidth, trim=0 0cm 0 1.5cm,
    clip]{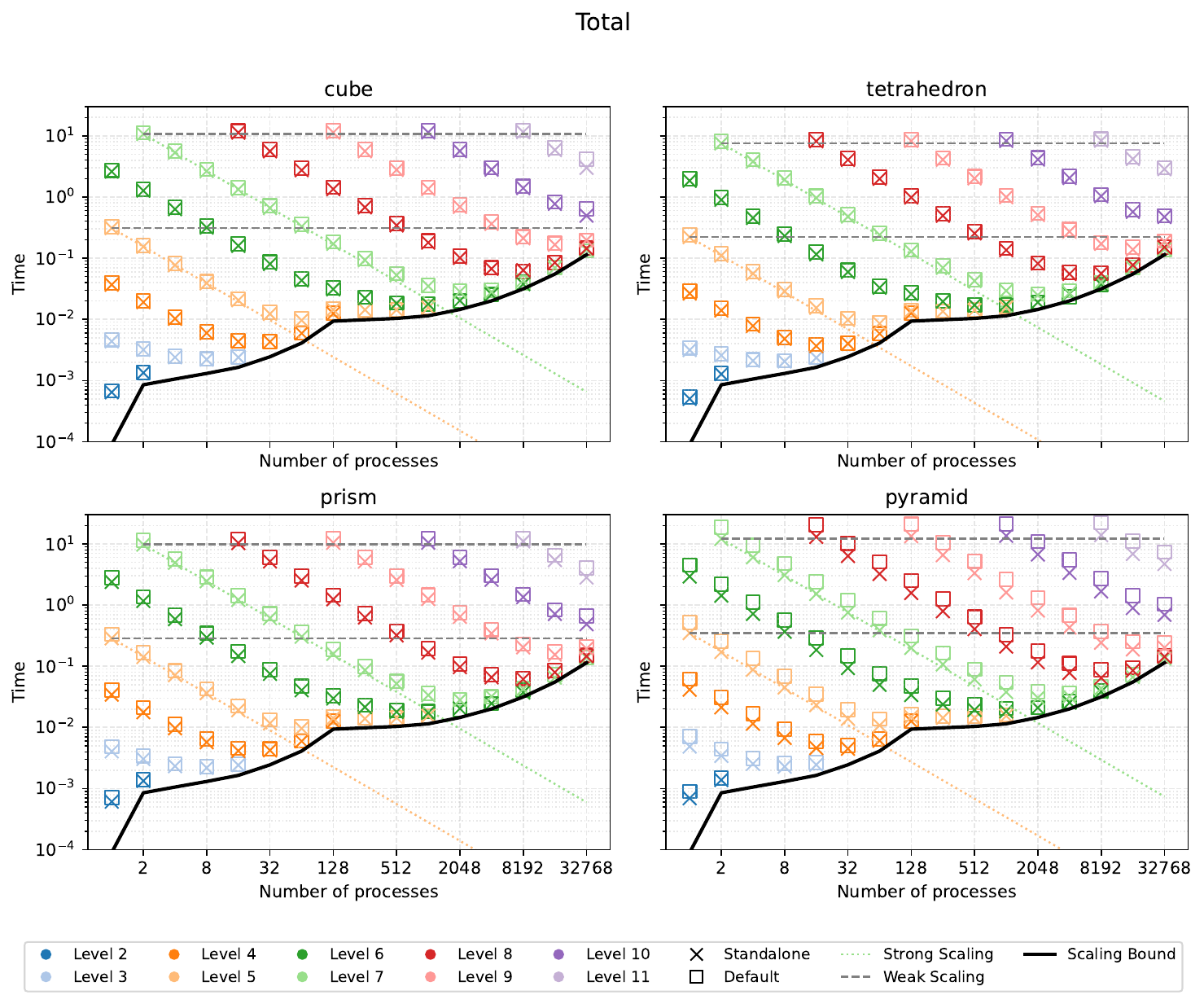}
    \caption{Performance plots for the \texttt{total} runtime.}
    \label{fig:total_grid}
\end{subfigure}

\begin{subfigure}{\textwidth}
    \centering
    \includegraphics[width=0.85\textwidth, trim=0 0cm 0 1.5cm,
    clip]{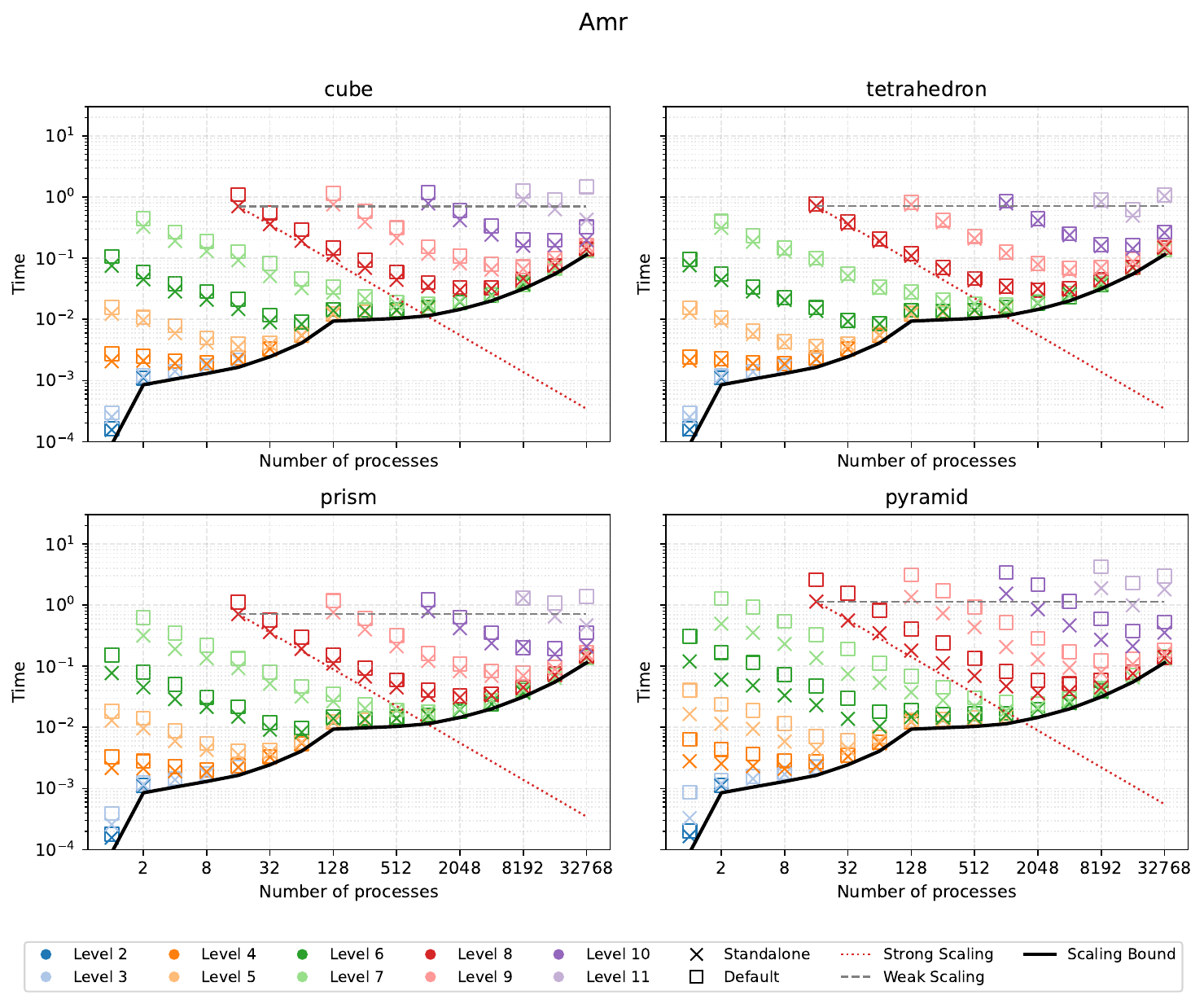}
    \caption{Performance plots for the \texttt{AMR} components combined.}
    \label{fig:AMR_grid}
\end{subfigure}
    \caption{Performance plots for the \texttt{total} runtime and \texttt{AMR} components. Each subplot shows scaling and timing results for the respective geometry.}
\end{figure}

\begin{figure}[p]
\begin{subfigure}{\textwidth}
    \centering
    \includegraphics[width=0.85\textwidth, trim=0 0cm 0 1.5cm,
    clip]{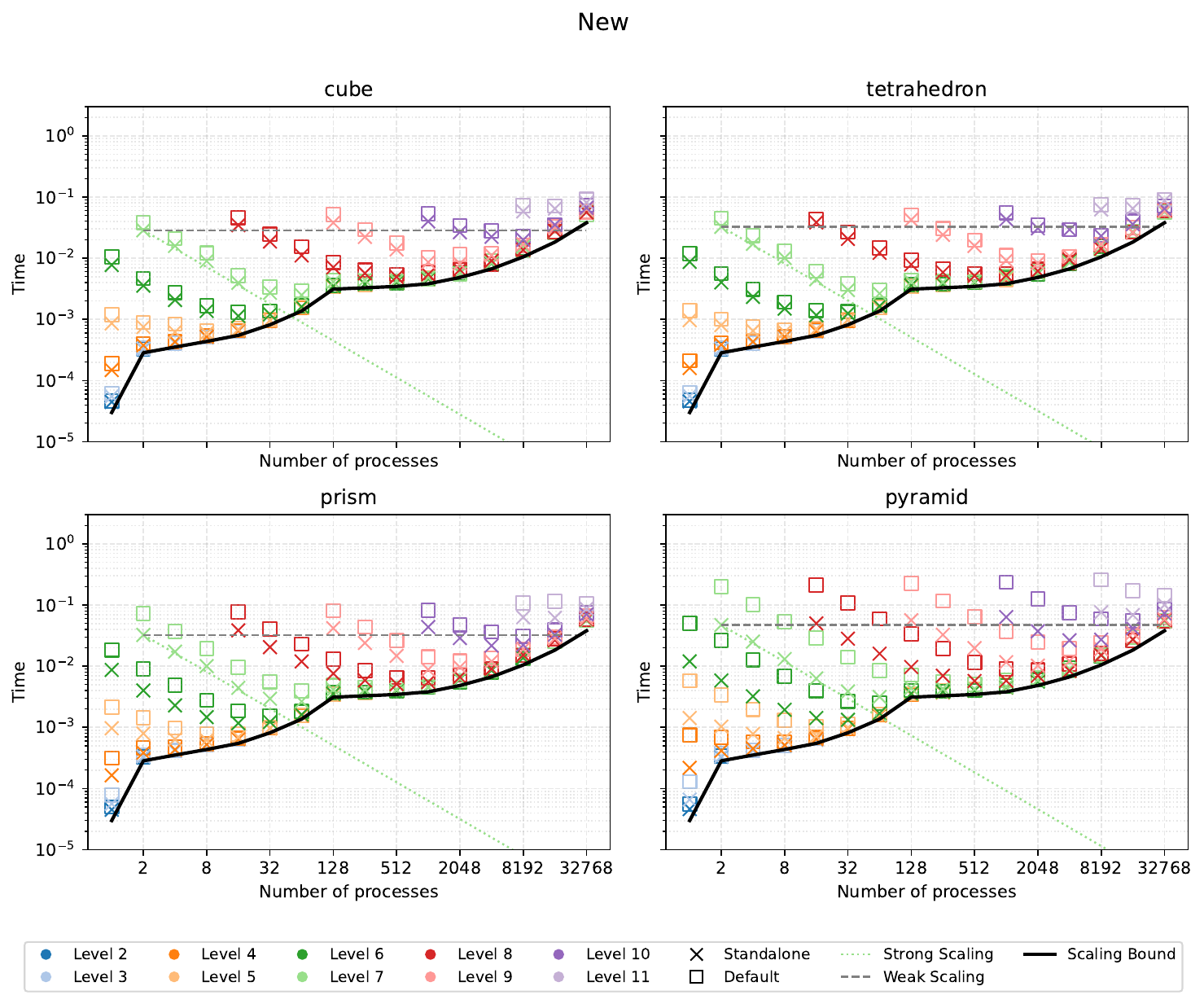}
    \caption{Performance plots for the \texttt{new} component.}
    \label{fig:new_grid}
\end{subfigure}

\begin{subfigure}{\textwidth}
    \centering
    \includegraphics[width=0.85\textwidth, trim=0 0cm 0 1.5cm,
    clip]{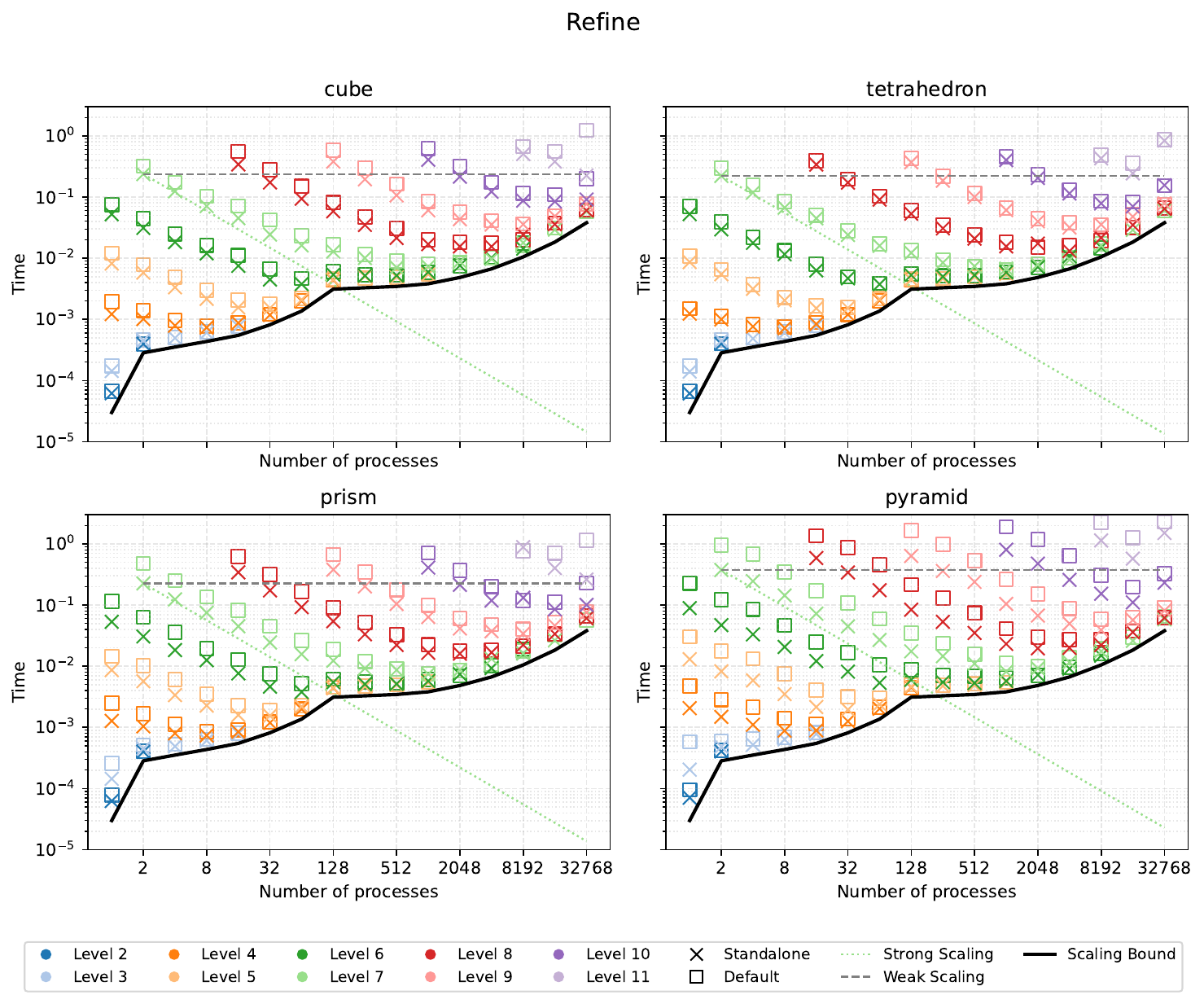}
    \caption{Performance plots for the \texttt{adapt} component.}
    \label{fig:refine_grid}
\end{subfigure}
\caption{Performance plots for the \texttt{new} and \texttt{adapt} component. Each subplot shows scaling and timing results for the respective geometry.}
\end{figure}

\begin{figure}[p]
\begin{subfigure}{\textwidth}    
    \centering
    \includegraphics[width=0.85\textwidth, trim=0 0cm 0 1.5cm,
    clip]{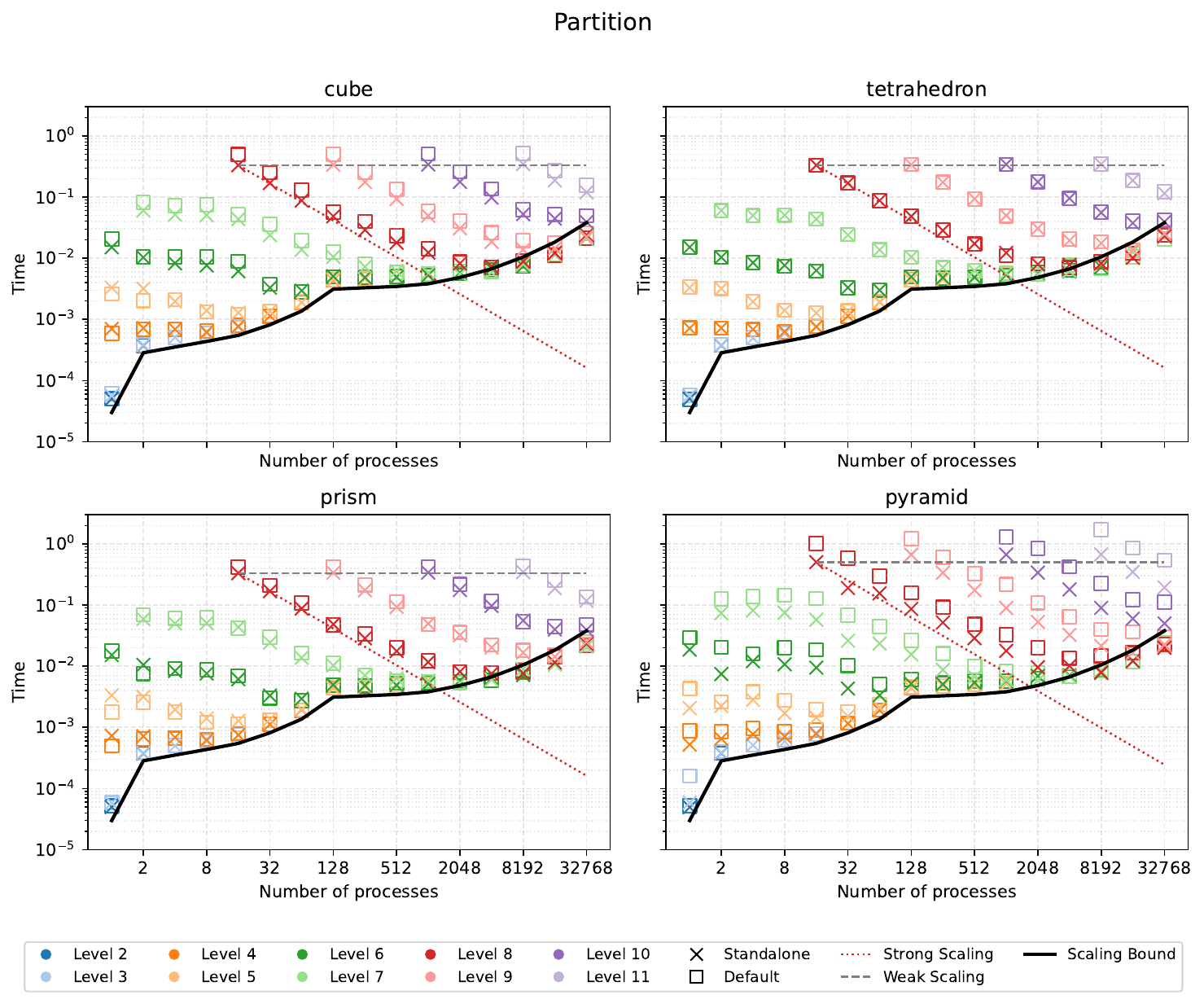}
    \caption{Performance plots for the \texttt{partition} component.}
    \label{fig:partition_grid}
\end{subfigure}

\begin{subfigure}{\textwidth}
    \centering
    \includegraphics[width=0.85\textwidth, trim=0 0cm 0 1.5cm,
    clip]{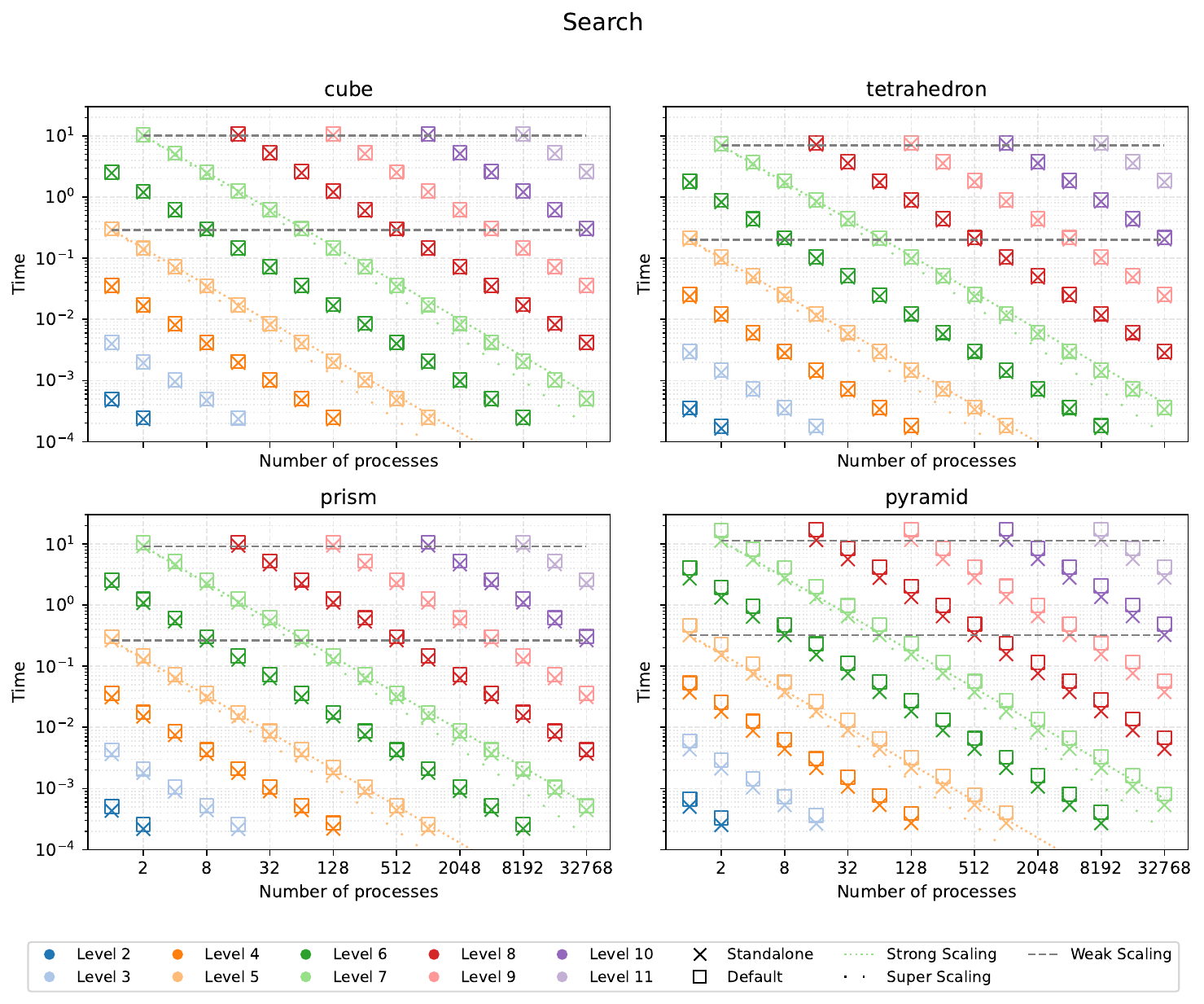}
    \caption{Performance plots for the \texttt{search} component.}
    \label{fig:search_grid}
\end{subfigure}
\caption{Performance plots for the \texttt{partition} and \texttt{search} component. Each subplot shows scaling and timing results for the respective geometry.}
\end{figure}

In \autoref{fig:total_grid}, we plot the total runtime of the old (default) scheme vs. the new (standalone) scheme for all 3D element classes for SEARCH.
First observe that there is a scaling boundary given by the recomputation of global offset arrays.
Up to this scaling boundary, both schemes show excellent weak and strong scaling behavior.

\autoref{fig:new_grid} shows the timing for NEW. Since the effort per element is minimal, the scaling barrier is hit much earlier. For $2^{15}$ MPI ranks, the runtime of new is dominated by the creation of the offset ranks.

\autoref{fig:refine_grid} shows the timing for ADAPT. It is the most expensive of the hierarchical mesh algorithms. It shows promising weak and strong scaling properties, but the performance is limited by the computation of the global offset arrays.

\autoref{fig:partition_grid} shows the timing for PARTITION. Since the effort per element is minimal, the scaling barrier is hit much earlier. 

In the pyramid case the partition actually changes. 
In all other cases, each rank has an equal number of elements before adaptation, and because of regular refinement also an equal number of elements after adaptation.
In those cases, most of the work is local copying and PARTITION is memory bound. 
This can be seen in the fact that the runtime does not significantly decrease until 16 MPI ranks are surpassed.
On the EPYC 7702 nodes, 16 cores share a memory channel, and the MPI ranks were filled sequentially.
After surpassing 16 cores new memory channels are used and good weak and strong scaling is observed until the scaling barrier is hit.

\begin{remark}   
In the PARTITION graphic, a small limitation is visible in our approach to compute the scaling barrier. Instead of outputting the timings of the offset calculations for each of the steps NEW, ADAPT and PARTITION separately, we added all contributions over one cycle and divided by three in postprocessing to get a bound for each of the components.
Apparently, the offset calculation takes different amounts of time for each of the three steps.
Hence, there are some data points below the scaling barrier for the PARTITION algorithm.
To avoid this, the lower bound can be measured separately for the three AMR algorithms.
The qualitative behavior is still apparent, with the scaling behavior of PARTITION being limited by the computation of the offsets.
\end{remark}

\autoref{fig:search_grid} shows the timing for SEARCH. As expected, it has perfect weak scaling and more than excellent strong scaling, since the depth of the SEARCH-tree decreases with more MPI-ranks.
\section{Discussion/Outlook}
\label{sec:outlook}
We developed a framework for compact representation of type-based SFCs that can be embedded into a 2:1 hypercube refinement.
We extended the approach of the Freudenthal-Kuhn triangulation to an incomplete set of inequalities, in that way obtaining discrete type-based SFCs for all standard 3D elements.

The new SFC has consistent time savings of up to $40 \%$ compared to state-of-the-art implementations in the AMR algorithms.
Even on top of a perfectly scaling SEARCH application, it still leads to a $6-14 \%$ improvement.
Its abstract formulation and implementation by C++ templated classes leads to more than a factor 4 reduction in lines of code.
Furthermore, the templated implementation is flexible for extension to higher dimensions.

In future papers, we will investigate face and vertex neighbors, which enable the high-level algorithms GHOST and BALANCE.
There will also be further investigation into the scaling barrier, where we will try to use the ideas from \cite{suh_evaluation_2020} to eliminate the need for a full exchange of offsets.

\section*{Acknowledgments}
The authors would like to thank David Knapp and Ole Albers for their helpful discussions.

\bibliographystyle{siamplain}
\bibliography{references}

\appendix
\section{Linear ID}
\label{sec:linearid}
Here we prove that $\linearid$ is a consecutive SFC-index, i.e. an SFC-index that takes consecutive values on leaves.
This provides the basis to construct an initial uniform refinement with NEW.
\begin{lemma}
\label{lemma:range}
For each element $e$ with ancestor $r$, the sum of number of descendants $\numdesc{s}$ of earlier siblings $s$ of ancestors $a$ up to $r$
\begin{equation} 
    \numdescsum{e}{r} < \numdesc{r}.
\end{equation}
\end{lemma}
\begin{proof}
    Inductively apply the inequality 
\begin{equation}
    \sum_{c\in children(e), c<s} \numdesc{c}<\numdesc{s}.
\end{equation}
\end{proof}

\begin{theorem}
$ \linearid:S\rightarrow\mathbb{N}$ is a consecutive SFC-index.
\end{theorem}
\begin{proof}
We first show the three properties of an SFC-index from \autoref{def:SFCindex}, starting with \itemref{item:ancestor}:
The sum definition consists of a subset of the non-negative terms of the sum of the $ \linearid$ of the element.
Hence, the ancestor of an element has at most the same $\linearid$ as the element.

Next for \itemref{item:injectivity}, let $e_1, e_2\in S$ be elements with same level and $\linearid$. 
We can represent both elements by their sequences of \emph{childids}: 
$e_1=(c_1,\dots, c_l), e_2=(d_1, \dots, d_l).$

In a proof by contradiction, we assume $e_1\neq e_2$.
Then there exists a minimal level $k$ for which the childids differ.
The nearest common ancestor $nca$ is represented by the sequence of $childids$ $(c_1, \dots, c_{k-1} ) = (d_1, \dots, d_{k-1} )$ and without loss of generality $c_k < d_k$.
The children of the nearest common ancestor that are ancestors of $e_1$ and $e_2$ are $a_1$ and $a_2$ respectively.
\begin{alignat*}{4}
    \linearid(e_1) = & \numdescsum{e}{root}&&  \\
        = &  \numdescsum{e}{a_1} && + \numdescsum{a_1}{root}\\
        < &  \numdesc{a_1} && + \numdescsum{a_1}{root}\\
        = &  \numdesc{a_1} + \siblingsum{a_1} && + \numdescsum{nca}{root}\\
        = &  \siblingsumequal{a_1}  && + \numdescsum{nca}{root}\\
        = &  \linearid(a_2) && \leq  \linearid(e_2)
\end{alignat*}
This is a contradiction to $ \linearid(e_1)= \linearid(e_2)$. Hence, $ \linearid \times level$ is injective.

To show \itemref{item:descendants}, $ \linearid(s)> \linearid(e)$ implies that $s$ is not a descendant of $e$. 
Since it is given that $e$ is also not a descendant of $s$, there must be a minimal index $k$ in the sequence of childids that differs.
With a similar inequality chain as in \itemref{item:injectivity}, the childid of $s$ at level $k$ must be bigger than the childid  of $e$ at that level.
Using that inequality chain once again, it follows that $ \linearid(d)< \linearid(s)$ for all descendants $d$ of $e$.

Finally, $ \linearid$ is injective on the leaves and due to \autoref{lemma:range}, its range is a subset of $\{0,\dots,\numdesc{root}-1\}$. Therefore, it is surjective and consecutive.
\end{proof}

\end{document}